\documentclass[11pt,letterpaper,reqno]{amsart}
\usepackage[T1]{fontenc}
\usepackage{lmodern,amsmath,amssymb,booktabs,array}
\usepackage[letterpaper,hmargin=1.03in,top=0.96in,bottom=1in]{geometry}
\usepackage[hidelinks]{hyperref}
\hypersetup{pdftitle={Householder Families of Proper Euler Magic Matrices},pdfauthor={Sanjit Singh Mehat}}
\newtheorem{theorem}{Theorem}
\newtheorem{lemma}[theorem]{Lemma}
\newtheorem{proposition}[theorem]{Proposition}
\newtheorem{corollary}[theorem]{Corollary}
\newtheorem{theoremA}{Theorem}

\newtheorem{theoremB}{Theorem}

\theoremstyle{remark}
\newcommand{\Q}{\mathbb{Q}}
\newcommand{\Z}{\mathbb{Z}}
\newcommand{\C}{\mathbb{C}}
\title{Householder Families of Proper Euler Magic Matrices}
\author{Sanjit Singh Mehat}
\date{22 September 2026. Revised 6 December 2026.}
\begin{document}
\begin{abstract}
For every $n\ge8$ we construct a nonconstant polynomial family of Euler
magic matrices from two Householder reflections and a permutation. Its
squared entries are pairwise distinct away from finitely many real parameters.
For every $n\ge15$ the defining vector has degree at most two and the
matrix entries have degree at most four. A quadratic change of parameter
gives a family proper at every real parameter. The construction
extends a family of P. M\"uller in order five. Signed cycles reduce the
two diagonal conditions to one quartic. In orders $n=4m+1$ with $m\ge4$,
this balanced quartic is unirational over $\Q$ and its proper rational
points are Zariski dense. Together with the small orders the construction
gives an independent proof that a proper integer Euler magic matrix of
positive order $n$ exists exactly when $n=1$ or $n\ge4$.
\end{abstract}
\maketitle

\section{Setting and result}
Indices run over $\{0,\ldots,n-1\}$, and $r(i)=n-1-i$ is reversal.
A matrix $M$ over $\Q$ or $\mathbb R$ is \emph{Euler magic} if, for some
$\gamma\ne0$,
\[
 M M^{\mathsf T}=\gamma I,\qquad
 \sum_i M_{i,i}^2=\sum_i M_{i,r(i)}^2=\gamma.
\]
It is \emph{proper} if its $n^2$ squared entries are pairwise distinct.
Euler's order-four matrix and M\"uller's order-eight octonion families
give classical and recent examples, respectively. M\"uller also proved
nonexistence over $\Q$ at order three~\cite{muller}.
Kominers constructed a proper order-five matrix by a coordinate
rotation~\cite{kominers}, and explicit integer examples in order six
are given in~\cite{six}. The author's tensor construction already gives a
proper order-nine matrix and examples in higher powers of three~\cite{tensor}.
In order nine the result below gives a polynomial family in the prescribed
two-reflection form.

For a column vector $v$ put $c=v^{\mathsf T}v$, $s=\sum_i v_i$ and
$H(v)=cI-2vv^{\mathsf T}$. Thus $H(v)^2=c^2I$. Write
$\mathbf1=(1,\ldots,1)^{\mathsf T}$ and $A=H(\mathbf1)H(v)$. Our
permutation convention is $M_q(v)_{ij}=A_{i,q(j)}$. It gives
$M_q(v)M_q(v)^{\mathsf T}=n^2c^2I$ for every $q$.

\begin{theorem}\label{thm:families}
Let $n=5$ or $n\ge8$. There are a permutation $q_n$ and a vector
$v_n(t)\in\Z[t]^n$ whose coordinates have no common complex zero,
such that $M_{q_n}(v_n(t))$ is Euler magic for every real $t$, with
$\gamma(t)=n^2(v_n(t)^{\mathsf T}v_n(t))^2$. The Gram and both diagonal
identities hold in $\Z[t]$. The matrix is proper for all but finitely many
$t\in\mathbb R$, and its members vary up to scalar multiplication.
The vector can be chosen of degree at most eight throughout this range
and at most two whenever $n\ge15$.
\end{theorem}

At integral $t$ the entries are integers. At $t=a/b\in\Q$ with $b\ne0$,
one may replace $v_n(a/b)$ by $b^e v_n(a/b)$, where $e=\deg v_n$. The resulting matrix is integral and $H(\lambda v)=\lambda^2H(v)$.
The order-five family is due to P. M\"uller (personal communication,
September 2026). The extension to every $n\ge8$ is the subject of this paper.

M\"uller also informed the author in September 2026 that S. D. Kominers had
obtained a construction in every order $n\ge6$, using Givens transformations
on the left and right. The Householder argument below was developed from
M\"uller's order-five family. Combining it with the small-order witnesses gives
an independent proof of the existence classification
(Corollary~\ref{cor:class}).

The two quartic diagonal conditions are derived in Section~\ref{sec:quartics}.
Proposition~\ref{prop:block} identifies their common value on balanced
blocks. With at least four free blocks, Theorem~\ref{thm:uniform} gives a
uniform proof of properness. Section~\ref{sec:finite} supplies polynomial
certificates for each smaller dimension required by Theorem~\ref{thm:families}.
\section{Two quartics}
\label{sec:quartics}

\begin{lemma}\label{lem:quartics}
Put $w_i=nv_i-2s$. The entries of $A=H(\mathbf 1)H(v)$ are
\begin{equation}\label{eq:entries}
 A_{ij}=nc\,\delta_{ij}-2(c+w_i v_j)
       =(n\delta_{ij}-2)c-2n v_i v_j+4s v_j .
\end{equation}
If $F$ is the fixed-point set of a permutation $\sigma$, its diagonal defect is
\begin{align*}
 D_\sigma(v)
 &=\sum_i A_{i,\sigma(i)}^2-n^2 c^2 \\
 &= n^2c^2(|F|-1)-4nc\sum_{i\in F}(c+w_i v_i)
      +4\sum_i(c+w_i v_{\sigma(i)})^2 .
\end{align*}
Thus $M_q(v)$ is Euler magic if and only if $c\ne0$ and
$D_q(v)=D_{q\circ r}(v)=0$.
\end{lemma}

\begin{proof}
Let $J=\mathbf 1\mathbf 1^{\mathsf T}$. Multiplying $H(\mathbf 1)=nI-2J$
by $H(v)=cI-2vv^{\mathsf T}$ gives \eqref{eq:entries}, since
$Jv=s\mathbf 1$. Squaring the entries $A_{i,\sigma(i)}$ and collecting
the terms containing $\delta_{i,\sigma(i)}$ gives the defect.
The main diagonal selects $\sigma=q$ and the antidiagonal selects
$\sigma=q\circ r$.
\end{proof}

\begin{lemma}[Inverse lemma]\label{lem:inverse}
For every permutation $\sigma$,
\[
 D_\sigma-D_{\sigma^{-1}}=-16ns E_\sigma,\qquad
 E_\sigma=\sum_i v_i\bigl(v_{\sigma(i)}^2-v_{\sigma^{-1}(i)}^2\bigr).
\]
A four-cycle carrying $a\longrightarrow b\longrightarrow c
\longrightarrow d\longrightarrow a$ contributes
$-(a-c)(b-d)(a+c-b-d)$ to $E_\sigma$.
\end{lemma}

\begin{proof}
The permutations $\sigma$ and $\sigma^{-1}$ have the same fixed points.
Reindexing preserves $\sum_i v_i v_{\sigma(i)}$ and
$\sum_i v_i^2v_{\sigma(i)}^2$ upon reversing $\sigma$.
The sum of the target squares is $c$ for either permutation.
In Lemma~\ref{lem:quartics} the difference therefore reduces to the term
in $w_i^2=n^2v_i^2-4ns v_i+4s^2$ that is linear in $v_i$.
Its coefficient gives $-16ns E_\sigma$.
Expanding the four summands of $E_\sigma$ on a four-cycle gives the factorization.
\end{proof}

If $q^2=r$, then $q\circ r=q^{-1}$. In this case $E_q=0$ makes the
two diagonal conditions coincide. M\"uller's order-five permutation has
one-line notation $(1,4,2,0,3)$ and satisfies $q^2=r$.
For the transpose, reflect the original vector across $\mathbf 1^\perp$,
permute it and rescale it. The resulting vector has middle coordinate $1$ and one signed four-cycle
$(x,y,-x,-y)$. The equation $x^{-2}+y^{-2}=10$ for its nonzero
coordinates also follows from the block formula below.

\section{Balanced blocks}
\label{sec:blocks}

A block of length $2h$ occupies positions $i_1,\ldots,i_h$ and their
mirrors. The cycle of $q$ visits the positions in the order
\[
 i_1,\ldots,i_h,r(i_1),\ldots,r(i_h),
\]
and the coordinates of $v$ in this order are
$(a_1,\ldots,a_h,-a_1,\ldots,-a_h)$. Thus $q^h=r$ on the block.
We use four-blocks $(x,y,-x,-y)$ and harmonic six-blocks
$(a,b,d,-a,-b,-d)$ with $ab+bd=ad$.
For nonzero $a,b,d$ the latter relation is $1/b=1/a+1/d$.

For odd $n$ the centre is the middle position, fixed by $q$ and carrying
the value $1$. For even $n$ the centre consists of four positions
$g<f<r(f)<r(g)$. The permutation fixes $f$ and cycles
$g\longrightarrow r(g)\longrightarrow r(f)\longrightarrow g$.
In slot order $(g,f,r(f),r(g))$ the four values are $(B,A,B-2A,-A)$.
Here $A,B$ denote the two scalar parameters of the even centre.

\begin{proposition}[Block calculus]\label{prop:block}
Let $v$ consist of one centre and disjoint blocks as above.
For each block $J$ put $c_J=\sum_{i\in J}v_i^2$ and
$P_J=\sum_{i\in J}v_i^2v_{q(i)}^2$. Then
\begin{equation}\label{eq:block}
 D_q(v)=D_{q\circ r}(v)=4n\,\Gamma(v),\qquad
 \Gamma(v)=K_0+\sum_J(nP_J-\kappa c_J).
\end{equation}
For the odd centre $(\kappa,K_0)=(n-4,0)$. For the even centre,
\begin{align*}
 \kappa&=(n-2)A^2+4AB-2B^2,\\
 K_0&=-(A-B)^2\bigl[(n+12)A^2+2(n-4)AB-(n-4)B^2\bigr].
\end{align*}
A four-block contributes $2g(x,y)$ to $\Gamma$, where
\[
 g(x,y)=2n x^2y^2-\kappa(x^2+y^2).
\]
\end{proposition}

\begin{proof}
Take $\sigma=q$ or $q\circ r$. Each has exactly one fixed position. Let
$u$ be its value and write
\[
 U=\sum_i v_i v_{\sigma(i)},\qquad
 T=\sum_i v_i v_{\sigma(i)}^2,\qquad
 P=\sum_i v_i^2v_{\sigma(i)}^2.
\]
Expanding the square in Lemma~\ref{lem:quartics}, using that
$\sum_i v_{\sigma(i)}^2=c$ and $\sum_i v_{\sigma(i)}=s$, gives
\begin{equation}\label{eq:moments}
 \frac{D_\sigma}{4n}=nP-4sT+c(2U-nu^2+2su).
\end{equation}
On a signed block the contributions to $s$ and $T$ cancel in opposite
pairs. For $\sigma=q$ the contribution to $U$ is zero on a four-block
and is $2(ab+bd-ad)=0$ on a harmonic six-block.
Replacing $q$ by $q\circ r$ negates the target coordinate on each
block. It preserves $P_J$ and still gives zero for the block moments
$U$ and $T$.

Denote the centre moments by $c_0,U_0,T_0,P_0$. Thus $s$, $U$ and $T$
come entirely from the centre, while $c=c_0+\sum_J c_J$ and
$P=P_0+\sum_J P_J$. Equation~\eqref{eq:moments} now has the form
\eqref{eq:block} with
\[
 \kappa=nu^2-2su-2U_0,\qquad
 K_0=nP_0-4sT_0-\kappa c_0.
\]
For the odd centre $s=u=c_0=U_0=T_0=P_0=1$. For the even centre
$s=2(B-A)$ and $c_0=6A^2-4AB+2B^2$. The pairs $(u,U_0)$ are
$(A,3A^2-4AB+B^2)$ for $q$ and $(-A,B^2-A^2)$ for $q\circ r$.
The two remaining moments agree for both permutations,
\begin{align*}
 T_0&=B^3-3AB^2+5A^2B-3A^3,\\
 P_0&=A^4+(A^2+B^2)(B-2A)^2+A^2B^2.
\end{align*}
Substitution gives the asserted constants for both diagonals, for any
number of blocks. Finally a four-block has
$c_J=2(x^2+y^2)$ and $P_J=4x^2y^2$.
\end{proof}
\begin{theoremA}\label{thm:one}
For $n=4m+1$, $m\ge1$, take the odd centre and $m$ free four-blocks.
Then $M_q(v)$ is Euler magic precisely on the absolutely irreducible
hypersurface
\[
 F_m=\sum_{l=1}^m\bigl(2n x_l^2y_l^2-(n-4)(x_l^2+y_l^2)\bigr)=0 .
\]
For $m=1$ its locus with $xy\ne0$ has equation $x^{-2}+y^{-2}=10$.
\end{theoremA}
\begin{proof}
The equation follows from Proposition~\ref{prop:block}, since $c\ge1$
for real coordinates. For irreducibility over $\C$, write $d=n-4$ and
view $F_m$ as a polynomial in $x_1$ with coefficients in the polynomial
ring in the remaining variables. Its leading coefficient is
$A=2ny_1^2-d$ and its constant term is
$B=-dy_1^2+\sum_{l=2}^m g(x_l,y_l)$. The two roots of $A$ are simple.
At either root $B$ is a nonzero polynomial, as setting the other blocks
to zero gives $-d^2/(2n)$. Thus $A$ and $B$ are coprime and $-B/A$
has a simple pole. A square in the fraction field has even valuation
at that pole. Hence $Ax_1^2+B$ is irreducible over the fraction field
and, by primitivity, over the polynomial ring. Dividing the one-block
equation by $x^2y^2$ gives the last assertion.
\end{proof}

One can also group the four-block terms in pairs, imposing
$g(x_i,y_i)+g(x_j,y_j)=0$ within each pair and reserving a triple when
$m\ge3$ is odd. This suggests studying subvarieties of $F_m=0$ with
separately coupled blocks. The proof below instead treats the whole
sum at once and applies to all four congruence classes.
\section{The uniform construction}\label{sec:uniform}

For each residue class we fix the centre, any harmonic six-block, and a
constant $k$ as in Table~\ref{tab:uniform-templates}. The triple in the third
column lists the first three entries of the six-block. All remaining
positions form $m$ free four-blocks $(x_l,y_l,-x_l,-y_l)$.

\begin{table}[ht]
\centering
\begin{tabular}{@{}ccccc@{}}
\hline
$n\bmod 4$ & Centre & Fixed triple & $m$ & $k$ \\
\hline
$0$ & core $(A,B)=(1,2/5)$ & --- & $(n-4)/4$ & $1$ \\
$1$ & middle & --- & $(n-1)/4$ & $1$ \\
$2$ & core $(A,B)=(1,1/3)$ & $(2,6/5,3)$ & $(n-10)/4$ & $n$ \\
$3$ & middle & $(3,15/8,5)$ & $(n-7)/4$ & $n$ \\
\hline
\end{tabular}
\caption{Templates for the uniform construction.}\label{tab:uniform-templates}
\end{table}

Let $K$ be the value of $\Gamma$ when the free coordinates are zero and
take $\kappa$ from Proposition~\ref{prop:block}. The equation $\Gamma=0$ is
\[
 K+2\sum_{l=1}^m\bigl(2n x_l^2y_l^2-\kappa(x_l^2+y_l^2)\bigr)=0.
\]
Set
\begin{equation}\label{eq:uniform-radius}
 \rho=\frac{k^2K/2-m\kappa}{k^2\kappa-2n},\qquad
 \alpha_l=2n y_l^2-\kappa,\qquad L=\kappa\rho-K/2.
\end{equation}

\begin{theoremB}\label{thm:uniform}
For each template with $m\ge4$, let $y^0\in\mathbb Q^m$ satisfy
$\sum_l(y_l^0)^2=\rho$, and put $p=(1/k,\ldots,1/k)$. Such a point
$y^0$ exists. For directions $w,d\in\mathbb Q^m$, set
\begin{equation}\label{eq:uniform-reflections}
 y=y^0-2\frac{y^0\cdot w}{w\cdot w}\,w,
 \qquad x=p-2\frac{\langle p,d\rangle_\alpha}
                         {\langle d,d\rangle_\alpha}\,d,
 \qquad \langle u,z\rangle_\alpha=\sum_l\alpha_l u_lz_l .
\end{equation}
Wherever the two denominators are nonzero, the resulting $M_q(v)$ is
Euler magic. On a nonempty Zariski-open subset of the space of
directions it is proper. With a suitable rational $w$ fixed, an affine
line of directions $d(t)$ gives a family as in Theorem~\ref{thm:families}
with $\deg v_n\le2$ and matrix entries of degree at most four.
\end{theoremB}

\begin{proof}
\emph{Rational points and the diagonal conditions.}
Substituting the four templates in \eqref{eq:uniform-radius} gives, in
the order of the residue classes,
\begin{align*}
 \rho_0&=\frac{625n^2-2212n+6048}{100(25n+18)},\\
 \rho_1&=\frac{(n-4)(n-1)}{4(n+4)},\\
 \rho_2&=\frac{323468n^3+84343n^2+22050n-18000}{900n(9n^2-8n-18)},\\
 \rho_3&=\frac{19649n^3+9588n^2+176n-448}{64n(n^2-4n-2)} .
\end{align*}
The first admissible dimensions are $20,17,26,23$, respectively.
Each displayed numerator and denominator has positive coefficients
after substituting $n=n_{\min}+h$ and expanding. For $\rho=a/b$ with
$a,b$ positive integers, represent $ab$ as a sum of four integer
squares by Lagrange's theorem. Dividing the four integers by $b$ and
adjoining $m-4$ zero coordinates gives $y^0$.

On the sphere $\sum_l y_l^2=\rho$, the diagonal condition becomes
$\sum_l\alpha_l x_l^2=L$. Equation~\eqref{eq:uniform-radius} gives
$\sum_l\alpha_l p_l^2=(2n\rho-m\kappa)/k^2=L$. The first reflection
preserves the sphere and the second preserves this quadratic equation.
Proposition~\ref{prop:block} now gives both diagonal identities. The
fixed centre contains the entry $1$, so $v\ne0$ at every rational
parameter where \eqref{eq:uniform-reflections} is defined.

\smallskip
\emph{Quadratics vanishing on the reflected family.}
Write $S(y)=\sum_l y_l^2-\rho$. We claim that if a polynomial
$P(x,y)\in\mathbb C[x,y]$ of total degree at most two vanishes
identically after \eqref{eq:uniform-reflections}, then
$P=\lambda S$ for a constant $\lambda$. The sphere is irreducible
over $\mathbb C$, since the degree-two part of a product of two
affine linear forms has rank at most two. In its function field $F$,
each $\alpha_l$ is nonzero: $2ny_l^2-\kappa$ is not a scalar multiple
of $S$. The generic fibre is the quadric with equation
$Q(x)=\sum_l\alpha_l x_l^2-L=0$. Its quadratic part has rank $m$,
so $Q$ is irreducible even over an algebraic closure of $F$.

For any symmetric bilinear form $B$ and points $a,b$ of equal norm,
$B(a-b,a-b)=2(B(a,a)-B(a,b))$. Reflection of $a$ in direction $a-b$
therefore reaches $b$ whenever this expression is nonzero. For the
sphere at $a=y^0$ and for the generic fibre at $a=p$, the exclusion is
a proper hyperplane section: the linear functional $B(a,\cdot)$ is
nonzero, and neither quadric is contained in a hyperplane. Thus the
first reflection is dominant on the sphere and the second is dominant
on the generic fibre. A polynomial vanishing on the reflected
parameters consequently vanishes on that fibre.

The ideal of this fibre over $\overline F$ is generated by $Q$.
Since $\deg_x P\le2$, the image of $P$ in $\overline F[x]$ is $hQ$
for some $h\in\overline F$. Write $a_i$ for the coefficient of $x_i^2$
in $P$. The total degree bound makes each $a_i$ a constant, and
$a_i=h\alpha_i$ for all $i$. If $h\ne0$, all $a_i$ are nonzero.
For distinct $i,j$, the quadratic $a_i\alpha_j-a_j\alpha_i$ then
vanishes on the sphere, so it is a constant multiple of $S$. Comparing
the square of a third coordinate makes the multiple zero. The
coefficient of $y_i^2$ then gives $a_j=0$, a contradiction.
It follows that $P$ maps to zero in $F[x]$. Its coefficients as a
polynomial in $x$ all belong to $(S)\subset\mathbb C[y]$. By the total
degree bound, only the constant-in-$x$ coefficient can be nonzero,
and it must be a scalar multiple of $S$. This proves the claim.

\smallskip
\emph{The signed entry comparisons.}
Column permutation preserves properness, so compare two distinct cells
of $A=H(\mathbf 1)H(v)$ and let
$D=A_{ij}-\epsilon A_{uv}$, $\epsilon\in\{1,-1\}$.
By \eqref{eq:entries}, the $c=v^{\mathsf T}v$ terms in $D$ give the
same coefficient to each $x_l^2$ and $y_l^2$. Here $s=\sum_i v_i$ is
constant because each free block sums to zero. The two products
$v_i v_j$ and $v_u v_v$ can alter at most two pure-square coefficients
in total. For $m\ge4$ some $x_a^2$ and some $y_b^2$ thus have the
same coefficient. If $D=\lambda S$, these coefficients are $0$ and
$\lambda$, respectively. Hence an identically vanishing signed difference
on the reflected family must already vanish in the unrestricted
coordinates.

To test the latter possibility uniformly in $n$, retain all fixed
positions and each free block containing one of $i,j,u,v$, and complete
this choice to four free blocks. Set the omitted free coordinates to
zero. The two cells stay distinct. Formula~\eqref{eq:entries} in the
retained positions is exactly its four-block version with the
\emph{original} dimension $n$ as coefficient. Thus an identity in
any larger template would yield one of the four-block identities.
This specialization takes place in the ambient polynomial ring.

In four blocks there are eight free variables. Each cell is a linear
combination of the $45$ monomials of total degree at most two, with
coefficients affine in a formal dimension $N$. For each unordered pair
of cells and each sign, the first certificate solves the $45$ affine
equations obtained by equating those coefficients.
The second constructs $H(v)$ directly at the points
$0,\,\pm e_i,\,e_i+e_j$ ($i<j$). These evaluations determine a
quadratic by recovering its constant, linear, square and mixed
coefficients. At each point it compares the entries
$NH(v)_{ij}-2\sum_l H(v)_{lj}$, again solving linear equations in $N$.
Both procedures give the positive integer roots in each residue class
shown below. No signed pair is an identity for every $N$.
\begin{center}
\begin{tabular}{@{}crrc@{}}
\hline
$N\bmod4$ & Cells & Signed pairs & Positive roots in class \\
\hline
$0$ & $400$ & $159{,}600$ & $4,8$ \\
$1$ & $289$ & $83{,}232$ & none \\
$2$ & $676$ & $456{,}300$ & $2,6,10$ \\
$3$ & $529$ & $279{,}312$ & none \\
\hline
\end{tabular}
\end{center}
Each procedure makes $978{,}444$ comparisons. The supplement includes
both implementations in its \texttt{theorem-b} directory. Each root
lies below the first admissible dimension of its own template.
Every signed difference therefore pulls back to a nonzero rational
function of $(w,d)$ for every admissible $n$.

There is also a short way to check the exclusions in the table.
In the order $x_1,y_1,\ldots,x_4,y_4$, evaluate each signed difference at
\[
 (17,3,37,23,41,11,29,19),\qquad (7,-23,11,29,-19,3,31,-5).
\]
An identity must vanish at both points. Solving the resulting two affine
equations in $N$ for each signed pair leaves exactly the same candidate
dimensions in the indicated classes. This rules out every admissible
dimension. Establishing an identity at a surviving dimension uses the
full coefficient or interpolation calculation.

\smallskip
\emph{A polynomial family of vector degree at most two.}
In the open set of proper parameters impose also
$\alpha_1\cdots\alpha_m\ne0$ and $\langle p,d\rangle_\alpha\ne0$.
Dominance on the sphere shows that each $\alpha_i$ is generically
nonzero. At such a $y$, $d\mapsto\langle p,d\rangle_\alpha$ is a
nonzero linear functional since $p_i=1/k$ for every $i$. These
conditions and the two denominator conditions therefore define
nonempty open sets in the affine space of directions. Their
intersection with the proper locus contains a rational point
$(w_*,d_*)$, since rational points of affine space are Zariski dense.

Fix $w=w_*$, hence also $y$ and $\alpha$, and take
$d(t)=d_*+te$ with $e\in\mathbb Q^m$ linearly independent of $d_*$.
Write $D(t)=\langle d(t),d(t)\rangle_\alpha$ and
$B(t)=\langle p,d(t)\rangle_\alpha$. Then
\[
 x_i(t)=\frac{p_iD(t)-2B(t)d_i(t)}{D(t)} .
\]
Since $B(0)D(0)\ne0$, we have $[p-x(t)]=[d(t)]$ on an open
set of the line. The right side varies with $t$, so $x(t)$ varies.
The unscaled vector has a fixed centre coordinate $1$, hence its
projective class varies as well. For real parameters the line $[v]$
is the unique one-dimensional eigenspace of $H(v)$, since $n>2$.
As $H(\mathbf 1)$ and the column permutation are fixed and invertible,
the resulting matrix therefore varies up to scalar multiplication.

Multiplication of the entire vector by $D(t)$ gives polynomial
coordinates of degree at most two. Divide by their polynomial gcd in
$\mathbb Q[t]$, then clear constant denominators. The resulting
$v_n\in\mathbb Z[t]^n$ still has degree at most two and its
coordinates have no common complex zero. The scaling at $t=0$ is
nonzero, since the centre coordinate before the gcd division is
$D(0)\ne0$. Thus every signed difference of distinct entries is
nonzero at $t=0$, and can vanish at only finitely many parameters.
The Gram and diagonal identities extend across cleared poles as
polynomial identities, using $H(\lambda v)=\lambda^2H(v)$.
At every real $t$ the squared norm is positive. Finally, each matrix
entry is quadratic in the vector coordinates, giving degree at most four.
\end{proof}
\subsection*{An example in order seventeen}
At $n=17$ take $m=4$, $k=1$ and $\kappa=13$. Choose
\[
 y=\tfrac1{21}(5,7,17,27),\qquad p=(1,1,1,1),\qquad d_*=(-4,4,-1,-2).
\]
Here $y\cdot y=52/21=\rho$. Taking $y^0=y$ and $w=(7,-5,0,0)$ in the first reflection fixes $y$. The weights satisfy $441(\alpha_1,\ldots,\alpha_4)
=(-4883,-4067,4093,19053)$. In the second reflection
of \eqref{eq:uniform-reflections} the multiplier
$2\langle p,d_*\rangle_\alpha/\langle d_*,d_*\rangle_\alpha$ is $26/21$,
so $21x=(125,-83,47,73)$.

Let $q$ fix slot $8$ and act by the four cycles
$(2j,2j+1,16-2j,15-2j)$ for $0\le j\le3$. Assigning the signed
block entries in cycle order and multiplying the entire vector by $21$ gives
\[
 v=(125,5,-83,7,47,17,73,27,21,-27,-73,-17,-47,-7,83,-5,-125).
\]
Its squared norm is $62{,}729$. Formula~\eqref{eq:entries} with columns
permuted by $q$ gives the first four entries of row zero as
$-146{,}288$, $395{,}292$, $-154{,}620$ and $-471{,}236$.
The Gram matrix is $1{,}066{,}393^2 I_{17}$, both diagonal square sums
are $1{,}066{,}393^2$, and the $289$ squared entries are distinct.

Taking $d(t)=(-4+t,4,-1,-2)$ gives a polynomial vector of degree at most
two after clearing the reflection denominator. Indeed, $[d(t)]$ varies
and can be recovered generically as $[p-x(t)]$. The centre fixes the
scale before clearing denominators, so the family varies projectively.
The proper specialization at $t=0$ excludes every identically vanishing
signed collision.
\section{The remaining families and their certificates}\label{sec:finite}
Theorem~\ref{thm:uniform} applies to $17,20,21$ and every $n\ge23$.
Table~\ref{tab:finite} gives the complement in the range of
Theorem~\ref{thm:families}. The degree $e$ is that of the vector
$v_n(t)$, the maximum of the degrees of its coordinates.
\begin{table}[ht]
\centering
\caption{Finite polynomial families. In every row $t=2$ gives a proper matrix.}
\label{tab:finite}
\begin{tabular}{@{}lrr@{}}\toprule
Orders $n$ & $e$ & Interpolation points $4e+1$\\\midrule
$5$ & 4 & 17\\
$8,10,11,14$ & 8 & 33\\
$9,12,13,15,16,18,19,22$ & 2 & 9\\\bottomrule
\end{tabular}
\end{table}

At $n=5$ we use M\"uller's polynomial vector. At the eight orders in the
last row, the vector comes from the templates of Section~\ref{sec:uniform}
with two or three free four-blocks. Here one may choose $k$ for the individual
dimension, exhibit a rational point on the sphere and check a single line
through the second quadric.

The four degree-eight families come from asymptotic directions on balanced
templates. Write $F$ for the remaining quartic, $p$ for a rational point on it,
and expand
\[
 F(p+\lambda d)=\lambda F_1(d)+\lambda^2 F_2(d)
                 +\lambda^3 F_3(d)+\lambda^4 F_4(d).
\]
When $F_1=F_2=0$ and $F_4\ne0$, the fourth intersection of the line with
the quartic occurs at $p-(F_3/F_4)d$. In order eight we use two four-cycles
with $q^2=r$, imposing $a+c=b+d$ on each so that Lemma~\ref{lem:inverse}
applies. In order ten we use a translated harmonic six-block and a
translated four-block. In order eleven the odd centre is joined to a
harmonic triple $(3\lambda,2\lambda,6\lambda)$ and a translated four-block.
In order fourteen the even core is joined to that harmonic triple and an
untranslated four-block. The accompanying polynomial coordinates suffice
to verify each resulting family directly.

\begin{proof}[Completion of the proof of Theorem~\ref{thm:families}]
The certificate for each order in Table~\ref{tab:finite} lists $q_n$, the coefficients of
each coordinate of $v_n(t)$ in ascending powers of $t$, and the primitive
matrix at $t=2$. The verifier checks that $q_n$ is a permutation and
that the coordinates of $v_n$ have constant gcd in $\Q[t]$. Thus
$v_n(t)$ is nonzero for every complex $t$. The Gram identity follows
from $H(v)^2=(v^{\mathsf T}v)^2I$.

Each diagonal defect has degree at most $4e$. Direct multiplication of
the two Householder matrices gives zero for both defects at every
integer from $-2e$ to $2e$, hence both vanish identically. At $t=2$,
division by the gcd of the integer entries gives the recorded matrix.
Counting its squared entries gives exactly $n^2$ distinct values.
Consequently each signed difference of distinct entries is a nonzero
polynomial, and only finitely many parameters can be improper.
Finally $v_n(2)$ and $v_n(3)$ are not proportional, as witnessed by a
nonzero two-by-two minor. The normalized reflection determines the
line spanned by $v_n$; even up to sign its simple eigenspace is unique
when $n>2$. Thus the matrix varies up to scalar multiplication.
Theorem~\ref{thm:uniform} gives $e\le2$ throughout its range. The
remaining dimensions $n\ge15$ in Table~\ref{tab:finite} are
$15,16,18,19,22$, all with $e=2$. Every entry in the table has $e\le8$.
This completes the proof, including the degree bounds.
\end{proof}

\section{Existence by order}\label{sec:class}
\begin{corollary}\label{cor:class}
A proper integer Euler magic matrix of positive order $n$ exists
if and only if $n=1$ or $n\ge4$.
\end{corollary}
\begin{proof}
The matrix $[1]$ gives order one. At order two, equality between the first
row square sum and the main diagonal square sum forces
$M_{0,1}^2=M_{1,1}^2$. This violates properness.
M\"uller proves that no rational Euler magic matrix exists at order
three~\cite[Theorem~1.2]{muller}. Euler's order-four matrix appears
in~\cite[\S1]{muller}. Theorem~\ref{thm:families} supplies integer
specializations in order five and every order at least eight.
An order-six matrix with $\gamma=18{,}500$ is given
in~\cite[Theorem~1.2]{six}. The author found the following order-seven witness in a search suggested by
M\"uller's near-misses and communicated it to him on 2 September 2026.
M\"uller subsequently reported finding an equivalent example in his own search.
The matrix is
\[
\begin{pmatrix}
-168&-294&-275&-134&-20&42&-46\\
88&-307&166&158&230&-22&68\\
56&98&-62&-109&314&-14&-292\\
180&-146&130&-54&-242&-45&-280\\
-118&24&-34&312&-36&260&-175\\
142&18&-256&234&-27&-266&-16\\
-327&4&148&52&-6&-264&-106
\end{pmatrix}.
\]
Direct multiplication gives $MM^{\mathsf T}=461^2 I_7$. The main and
reverse diagonal square sums are both $461^2$, and the 49 absolute
values are distinct. These four small witnesses are also given as
integer arrays in the supplement.
\end{proof}

\begin{corollary}\label{cor:real}
For $n=5$ and every $n\ge8$, there is a projectively nonconstant
polynomial family of the prescribed form that is proper for every
real parameter. If the vector in Theorem~\ref{thm:families} has degree
$e$, the new vector has degree at most $2e$ and its matrix entries
have degree at most $4e$. In particular the bounds for $n\ge15$ are
four and eight, respectively.
\end{corollary}
\begin{proof}
Each signed difference of two distinct entries of the original matrix
is a nonzero real polynomial. The union $E$ of their real root sets is
finite. Take an integer $T$ above every root in $E$, using $T=0$ if
$E$ is empty, and replace $v_n(t)$ by $v_n(T+t^2)$. The Gram and
diagonal identities persist under substitution, and $T+t^2$ avoids $E$
for all real $t$. A common complex zero of the new coordinates would
give a common complex zero of the old ones at its image. The
substitution is injective on $\Q(t)$, so a nonconstant ratio of
matrix entries stays nonconstant. The vector degree at most doubles,
and $H(v)$ is quadratic in the vector coordinates.
\end{proof}

\section{Geometry of the balanced quartic}\label{sec:geometry}
\begin{proposition}\label{prop:geometry}
For each template of Theorem~\ref{thm:uniform}, the closure of the
fixed-$k$ reflection image in the block coordinates is rational over
$\Q$ of dimension $2m-2$. For $n=4m+1$ and $m\ge4$, the entire affine
quartic $F_m=0$ of Theorem~\ref{thm:one} is unirational over $\Q$.
Its rational points yielding proper matrices are Zariski dense.
\end{proposition}

\begin{proof}
The directions in \eqref{eq:uniform-reflections} are projective. On the
open set where both reflections move their base points, the image
recovers the directions as $[y^0-y]$ and $[p-x]$. This open set is
nonempty by the dominance on the sphere and its generic fibre proved
above. The fixed-$k$ image closure is therefore birational over $\Q$ to
$\mathbb P^{m-1}\times\mathbb P^{m-1}$. The dimension is preserved on
passing to projective matrices. Removing the fixed outer factors recovers
$[H(v)]$, whose simple eigenspace is $[v]$ where $v^{\mathsf T}v\ne0$.
The fixed coordinate $1$ then determines $v$.

For $n=4m+1$ put $\kappa=n-4$. Here $K=0$, and
\eqref{eq:uniform-radius} gives
\[
 \rho(k)=\frac{m\kappa}{2n-\kappa k^2}.
\]
Choose $y^0$ of squared norm $\rho(1)$ as in
Theorem~\ref{thm:uniform}. Vary $(k,z)$ on the conic
$\kappa k^2+(2n-\kappa)z^2=2n$. Its projective closure is smooth
and has the rational point $(k,z)=(1,1)$, hence is rational over $\Q$.
Where $kz\ne0$, the vector $y^0/z$ has squared norm $\rho(k)$.
Use it as the first base point and $p(k)=(1/k,\ldots,1/k)$ as the
second. The same reflections map the product of this conic and the two
projective direction spaces rationally into $F_m=0$.

This map is generically finite onto its image. Indeed, from
$R=\sum_l y_l^2$ one recovers
\[
 z^2=\frac{\rho(1)}{R},\qquad
 k^2=\frac{2n-m\kappa/R}{\kappa}.
\]
For each of the at most four choices of $(k,z)$ the moving directions
are recovered as $[y^0/z-y]$ and $[p(k)-x]$. Both are defined on a
nonempty open set, as is already seen at $(k,z)=(1,1)$.
Thus the image has dimension $1+2(m-1)=2m-1$. Its closure fills
the irreducible hypersurface of Theorem~\ref{thm:one}, proving
unirationality. The properness conditions define an open set on that
hypersurface, and Theorem~\ref{thm:uniform} supplies a point in it at
$k=1$. Rational points of the rational source are Zariski dense on the
preimage of this open set, proving the claimed density.
\end{proof}

\section{Two-reflection families in orders six and seven}
The question left by Theorem~\ref{thm:families} is whether orders six and
seven admit a nonconstant family of the prescribed form, proper at a
generic parameter. M\"uller has supplied an individual proper order-seven
example of that form (personal communication, September 2026).
A rational point alone does not supply a rational curve of proper
examples through it.

At $n=7$ the odd centre and a single untranslated harmonic block give
a concrete obstruction. Write $b=ad/(a+d)$ for the middle value of the
triple $(a,b,d)$, assuming the entries are nonzero. Substitution in
Proposition~\ref{prop:block} gives, with $X=1/a$ and $Y=1/d$,
\[
 X^2+XY+Y^2=14/3.
\]
Indeed $a^2+b^2+d^2=(a^2+ad+d^2)^2/(a+d)^2$ and
$a^2b^2+b^2d^2+d^2a^2=2a^2d^2(a^2+ad+d^2)/(a+d)^2$.
For rational $X,Y$, scale out their common power of $2$ so they are
both $2$-integral and at least one is a unit. Their quadratic form
is then odd, so its original $2$-adic valuation was even. But
$v_2(14/3)=1$. This excludes the indicated nondegenerate template.
Other permutations or translated blocks lead to different equations.
We leave the existence of nonconstant families in the prescribed form
at both orders open.

\section*{Computational supplement}
The Python verification code and its exact certificates are archived
at commit \texttt{a36f6ff0eb11} in the GitHub repository
\begin{center}
\href{https://github.com/Bome2017/euler-magic-householder-families/tree/a36f6ff0eb1192a540246ba8a96f2a1f0a527930}{\texttt{github.com/Bome2017/euler-magic-householder-families}}.
\end{center}
\noindent From its \texttt{supplement/} directory, run
\mbox{\texttt{python3 -B verify\_all.py}} with Python~3.9 or later and SymPy installed.
The finite data are in \texttt{finite/certificates.json}
relative to that directory.
The program reconstructs the thirteen finite families, checks the small
integer witnesses and replays the symbolic block identities and both
finite comparisons in the proof of Theorem~\ref{thm:uniform}.
Both computations treat $n$ as an indeterminate. The ancillary files
include a copy of this supplement and the standalone verifier
\texttt{householder-independent-check.js}, runnable with Node.js. The
latter independently reproduces the table of signed comparisons and
checks the integer examples in orders seven and seventeen. It also
performs a shorter exclusion test, described in
Section~\ref{sec:uniform}.
The classification is proved here by a written argument with exact
computational certificates. A complete Lean formalization of this
classification remains open.

\section*{Acknowledgements}
I thank Peter M\"uller for communicating his order-five family, for the
order-seven Householder example, and for drawing my attention to Scott
Duke Kominers's independent construction. AI tools assisted with the
proofs, the degree bounds and geometric extension, the verification
code, and the preparation of the manuscript.

\end{document}